\documentclass[11pt]{amsart}

\usepackage{amsmath,amssymb,amsthm,mathtools}
\numberwithin{equation}{section}
\usepackage{enumitem}
\usepackage{microtype}
\usepackage{hyperref}
\usepackage[margin=1.15in]{geometry}

\newtheorem{theorem}{Theorem}[section]
\newtheorem{lemma}[theorem]{Lemma}

\newtheorem{corollary}[theorem]{Corollary}
\newtheorem{remark}[theorem]{Remark}

\newcommand{\R}{\mathbb R}

\newcommand{\eps}{\varepsilon}
\newcommand{\1}{\mathbf 1}
\newcommand{\T}{\mathbb T}
\newcommand{\Tn}{\mathcal T_{n}}
\DeclareMathOperator{\sgn}{sgn}

\title[Sharp $L^1$ concentration inequalities]
{Sharp $L^1$ concentration inequalities\\
for trigonometric polynomials}

\author{Nika Areshidze}
\address{
Department of Mathematics,
University of California, Irvine,
Irvine, CA 92697, USA
}
\email{nareshid@uci.edu}



\date{}

\hypersetup{
hidelinks,
pdftitle={Sharp L1 concentration inequalities for trigonometric polynomials},
pdfauthor={Nika Areshidze}
}

\begin{document}

\begin{abstract}
We determine the least measure of a set carrying a fraction
$\alpha$ of the $L^1$-norm of a nonzero real trigonometric polynomial
of degree at most $n$. For every $0<\alpha<1$ we prove that each
extremal set is an interval and characterize all extremal polynomials.
For $\alpha=1/2$ we obtain $\pi/(n+1)$ for every $n\ge1$, proving
a conjecture of Malykhin and Ryutin.
\end{abstract}

\maketitle
\raggedbottom

\setlength{\abovedisplayskip}{5pt plus 2pt minus 2pt}
\setlength{\belowdisplayskip}{5pt plus 2pt minus 2pt}
\setlength{\belowdisplayshortskip}{4pt plus 2pt minus 2pt}

\section{Introduction}

Let $\T=\R/(2\pi\mathbb Z)$ be equipped with Lebesgue measure
and let $\Tn$, $n\ge1$, be the space of real trigonometric polynomials
$$T(x)=a_{0}+\sum_{k=1}^n(a_{k}\cos kx+b_{k}\sin kx).$$
Write $\|T\|_{1}=\int_{\T}|T(x)|\,dx$. All sets are measurable and are
identified up to sets of measure zero. For $0<\alpha<1$ put
$$m_{n}(\alpha)=\inf\left\{|E|:\ E\subseteq\T,\quad
0\ne T\in\Tn,\quad
\int_{E}|T(x)|\,dx\ge\alpha\|T\|_{1}\right\}.$$

Malykhin and Ryutin \cite{MR} asked for the sharp
$L^1$ Remez constant and discussed the problem for general $\alpha$.
We fix the measure $2a$, $0\le a\le\pi$, and maximize the fraction
of the norm captured by a set of that measure. We call $(T,E)$
\emph{admissible} for $a$ if $T\in\Tn$, $\|T\|_{1}=1$ and
$E\subseteq\T$ has measure $2a$. Put
$$A_{n}(a)=\sup_{\substack{T\in\Tn,\ \|T\|_{1}=1\\
E\subseteq\T,\ |E|=2a}}
\int_{E}|T(x)|\,dx.$$
An admissible pair $(T_{0},E_{0})$ is \emph{extremal} for $A_{n}(a)$ if
$\int_{E_{0}}|T_{0}(x)|\,dx=A_{n}(a)$.

\begin{theorem}\label{Theorem 1.1}
Let $n\ge1$ and $0<a<\pi$. Then
\begin{equation}\label{Equation 1.1}
A_{n}(a)=\max_{\substack{T\in\Tn\\ \|T\|_{1}=1}}
\int_{-a}^a T(x)\,dx.
\end{equation}
The maximizer $T_{a}$ in \eqref{Equation 1.1} is unique. It is even, positive on
$[-a,a]$ and has $2n$ simple zeros in $\T\setminus[-a,a]$. All extremal
pairs for $A_{n}(a)$ are given by
$$E_{0}=x_{0}+[-a,a],\qquad
T_{0}(x)=\pm T_{a}(x-x_{0}),\qquad x_{0}\in\T.$$
\end{theorem}

By Lemma~\ref{Lemma 2.1}, $A_{n}$ is continuous and strictly
increasing from $0$ to $1$. Fix $0<\alpha<1$ and let
$a\in(0,\pi)$ be the unique number satisfying $A_{n}(a)=\alpha$.

Suppose that $0\ne T\in\mathcal{T}_{n}$ and $E\subseteq\T$ satisfy
$$\int_{E}|T(x)|\,dx\geq\alpha\|T\|_{1}.$$
Writing $|E|=2b$, we obtain
$$A_{n}(b)\geq\frac{\int_{E}|T(x)|\,dx}{\|T\|_{1}}
\geq\alpha=A_{n}(a).$$
By strict monotonicity of $A_{n}$, we have $b\geq a$, and hence
$|E|\geq 2a$. Thus $m_{n}(\alpha)\geq 2a$.

On the other hand, let $(T_{0},E_{0})$ be an extremal pair for
$A_{n}(a)$. Then
$$|E_{0}|=2a,\qquad
\int_{E_{0}}|T_{0}(x)|\,dx=A_{n}(a)=\alpha.$$
Consequently, $m_{n}(\alpha)\leq 2a$. Combining these inequalities
gives
\begin{equation}\label{Equation 1.2}
m_{n}(\alpha)=2a=2A_{n}^{-1}(\alpha).
\end{equation}

The case $\alpha=1/2$ was considered by Benyamini, Kro\'o and Pinkus
\cite{BKP} in connection with $L^1$-approximation of functions with
small support. Malykhin and Ryutin \cite[Theorem~1]{MR} proved that
$m_{n}(1/2)=\pi/(n+1)$ for all sufficiently large $n$ and determined
all extremal pairs. They conjectured that the same result holds for
every $n\ge1$ \cite{MR}. We deduce their conjecture from
Theorem~\ref{Theorem 1.1}.

\begin{corollary}\label{Corollary 1.2}
Let $n\geq1$, $0\ne T\in\mathcal{T}_{n}$ and $E\subseteq\T$. If
$$\int_{E}|T(x)|\,dx\geq\frac{1}{2}\int_{\T}|T(x)|\,dx,$$
then $|E|\geq\pi/(n+1)$. Equality holds precisely when, up to a
common translation, $E=E_{0}$ and $T/\|T\|_{1}=\pm T_{0}$, where
$$E_{0}=\left[-\frac{\pi}{2(n+1)},\frac{\pi}{2(n+1)}\right],
\quad T_{0}=\frac{R_{n}}{\|R_{n}\|_{1}},
\quad R_{n}(x)=\frac{\cos((n+1)x)}
{\cos x-\cos\left(\frac{\pi}{2(n+1)}\right)}.$$
The quotient is understood by continuity at the endpoints of $E_{0}$.
\end{corollary}

\begin{proof}
By Theorem~\ref{Theorem 1.1} and \eqref{Equation 1.2}, every extremal set for
$m_{n}(1/2)$ is an interval on which the extremal polynomial has
constant sign. The result follows from the interval case of Malykhin
and Ryutin \cite[Section~3, case $K=1$]{MR}, valid for every $n\geq1$.
\end{proof}

Malykhin and Ryutin \cite{MR} also asked for the sharp
constant $\mathcal C_{1}(n,\beta)$ in the $L^1$ Remez inequality
$$\int_{\T}|T(x)|\,dx\le\mathcal C_{1}(n,\beta)\int_{B}|T(x)|\,dx,
\qquad T\in\Tn,\quad |B|=\beta,\quad 0<\beta<2\pi.$$
For $T\ne0$ put $E=\T\setminus B$ and $a=\pi-\beta/2$. Then
$$\int_{B}\frac{|T(x)|}{\|T\|_{1}}\,dx
=1-\int_{E}\frac{|T(x)|}{\|T\|_{1}}\,dx\ge 1-A_{n}(a),$$
with equality precisely when $(T/\|T\|_{1},E)$ is extremal for $A_{n}(a)$.
Since the bound is attained, we obtain
\begin{equation}\label{Equation 1.3}
\mathcal C_{1}(n,\beta)=\frac{1}{1-A_{n}(\pi-\beta/2)}.
\end{equation}

Theorem~\ref{Theorem 3.1} below provides a characterization of
the sharp constant $\mathcal{C}_{1}(n,\beta)$ for every
$n\geq1$ and $0<\beta<2\pi$.

\section{Proof of Theorem~\ref{Theorem 1.1}}

In this section we fix the measure $2a$ and write $\alpha=A_{n}(a)$.
For this value of $\alpha$ we have
$$\int_{E}|T(x)|\,dx\le\alpha\|T\|_{1}\qquad T\in\Tn,\ |E|=2a.$$
We use this bound first with $E$ fixed and then with $E$ varying.

\begin{lemma}\label{Lemma 2.1}
The supremum defining $A_{n}(a)$ is attained, and $A_{n}$ is continuous
and strictly increasing from $0$ to $1$ on $[0,\pi]$. If $0<a<\pi$
and $(T_{0},E_{0})$ is extremal, then, up to a null set,
$E_{0}=\{|T_{0}|>c\}$ for some $c>0$. Moreover,
\begin{equation}\label{Equation 2.1}
\int_{E_{0}}H(x)\sgn T_{0}(x)\,dx=\alpha\int_{\T} H(x)\sgn T_{0}(x)\,dx
\qquad H\in\Tn.
\end{equation}
\end{lemma}

\begin{proof}
For fixed $T\in\Tn$ put
$$M(T,a)=\sup_{|E|=2a}\int_{E}|T(x)|\,dx.$$

Suppose that $T$ is nonconstant and $0<a<\pi$.
Since every level set of $|T|$ is finite, the function
$$F(s)=|\{x\in\T:|T(x)|>s\}|$$
is continuous. Since $F(0)=2\pi$ and $F(\|T\|_{\infty})=0$,
there exists $c>0$ such that the set
$$E_{T}=\{x\in\T:|T(x)|>c\}$$
has measure $2a$. We claim that
\begin{equation}\label{Equation 2.2}
M(T,a)=\max_{|E|=2a}\int_{E}|T(x)|\,dx
=\int_{E_{T}}|T(x)|\,dx.
\end{equation}

Indeed, let $E\subseteq\T$ be any measurable set of measure $2a$.
Since $|E_{T}\setminus E|=|E\setminus E_{T}|$, we have
\begin{align*}
\int_{E_{T}}|T(x)|\,dx-\int_{E}|T(x)|\,dx
&=\int_{E_{T}\setminus E}|T(x)|\,dx
-\int_{E\setminus E_{T}}|T(x)|\,dx\\
&\geq c|E_{T}\setminus E|-c|E\setminus E_{T}|\\
&=0.
\end{align*}
The inequality is strict if $|E_{T}\setminus E|>0$. This proves
\eqref{Equation 2.2}.

For constant $T$ or $a\in\{0,\pi\}$, any set of the
prescribed measure suffices.

Now, for every $T,U\in\Tn$ and every measurable set
$E\subseteq\T$ of measure $2a$, we have
\begin{align*}
\int_{E}|T(x)|\,dx
&\leq\int_{E}|U(x)|\,dx+\int_{E}|T(x)-U(x)|\,dx\\
&\leq M(U,a)+\|T-U\|_{1}.
\end{align*}
Taking the supremum over all such sets $E$ and interchanging
$T$ and $U$, we obtain
$$|M(T,a)-M(U,a)|\leq\|T-U\|_{1}.$$
Thus $M(\cdot,a)$ is continuous and attains its maximum
on the compact unit sphere of $\Tn$. Consequently, there
exists an admissible pair $(T_{0},E_{0})$ such that
$$A_{n}(a)=\max_{\substack{T\in\Tn\\\|T\|_{1}=1}}M(T,a)
=M(T_{0},a)=\int_{E_{0}}|T_{0}(x)|\,dx.$$

For $0<a<\pi$, take $T(x)=(1+\cos x)/(2\pi)$ and $E=[-a,a]$.
Since $\|T\|_{1}=1$, we obtain
$$A_{n}(a)\geq\frac{1}{2\pi}\int_{-a}^{a}(1+\cos x)\,dx
=\frac{a+\sin a}{\pi}>\frac{a}{\pi}.$$
Since every normalized constant gives $a/\pi$, the polynomial
$T_{0}$ in any extremal pair $(T_{0},E_{0})$ is nonconstant.
Hence, by the uniqueness of the maximizing set in
\eqref{Equation 2.2}, we have
$$E_{0}=\{x\in\T:|T_{0}(x)|>c\}$$
up to a null set for some $c>0$.

Let $0\leq b<a\leq\pi$ and choose extremal pairs
$(T_{0},E_{0})$ and $(T_{1},E_{1})$ for $A_{n}(a)$ and
$A_{n}(b)$, respectively. By nonatomicity of Lebesgue measure,
we may choose measurable sets
$D\subseteq E_{0}$ and $G\subseteq\T\setminus E_{1}$
such that $|D|=|G|=2(a-b)$. Since
$$|E_{0}\setminus D|=2b,\qquad |E_{1}\cup G|=2a,$$
we have
\begin{align*}
A_{n}(b)&\geq\int_{E_{0}\setminus D}|T_{0}(x)|\,dx
=A_{n}(a)-\int_{D}|T_{0}(x)|\,dx,\\
A_{n}(a)&\geq\int_{E_{1}\cup G}|T_{1}(x)|\,dx
=A_{n}(b)+\int_{G}|T_{1}(x)|\,dx.
\end{align*}
Consequently,
\begin{align*}
0<\int_{G}|T_{1}(x)|\,dx
&\leq A_{n}(a)-A_{n}(b)\\
&\leq\int_{D}|T_{0}(x)|\,dx\\
&\leq 2(a-b)\max_{\substack{T\in\Tn\\\|T\|_{1}=1}}
\|T\|_{\infty}.
\end{align*}
The first inequality follows from the fact that $T_{1}$
has only finitely many zeros, and the maximum is finite
by compactness. Thus $A_{n}$ is continuous and strictly
increasing on $[0,\pi]$. Clearly, $A_{n}(0)=0$ and
$A_{n}(\pi)=1$.

Finally, to prove \eqref{Equation 2.1}, we use the first
variation argument of Malykhin and Ryutin \cite{MR}.
Fix $0<a<\pi$ and let $(T_{0},E_{0})$ be an extremal
pair for $A_{n}(a)$. For $H\in\Tn$ put
$$\varphi(t)=\alpha\|T_{0}+tH\|_{1}
-\int_{E_{0}}|T_{0}(x)+tH(x)|\,dx,$$
where $\alpha=A_{n}(a)$. By the definition of $A_{n}(a)$,
we have $\varphi(t)\geq0$ for every $t\in\R$, while
$\varphi(0)=0$ by extremality.

For each $x$ such that $T_{0}(x)\ne0$, $T_{0}(x)+tH(x)$ has the
same sign as $T_{0}(x)$ for all sufficiently small $|t|$. Thus,
$$\lim_{t\to0}
\frac{|T_{0}(x)+tH(x)|-|T_{0}(x)|}{t}
=H(x)\sgn T_{0}(x).$$
Moreover,
$$\left|\frac{|T_{0}(x)+tH(x)|-|T_{0}(x)|}{t}\right|
\leq |H(x)|.$$
Since $T_{0}$ has only finitely many zeros, by dominated convergence
$\varphi$ is differentiable at zero. Hence, by minimality,
$$0=\varphi'(0)
=\alpha\int_{\T}H(x)\sgn T_{0}(x)\,dx
-\int_{E_{0}}H(x)\sgn T_{0}(x)\,dx,$$
which proves \eqref{Equation 2.1}.
\end{proof}

Fix $0<a<\pi$ and an extremal pair $(T_{0},E_{0})$. With $c>0$ as in
Lemma~\ref{Lemma 2.1}, put
$$F=\overline{\{x\in\T:|T_{0}(x)|<c\}},\qquad E_{0}=\T\setminus F.$$
Since $\{|T_{0}|<c\}\subseteq F\subseteq\{|T_{0}|\le c\}$, this
choice of $E_{0}$ changes the set only on the finite level set
$\{|T_{0}|=c\}$.

\begin{lemma}\label{Lemma 2.2}
The polynomial $T_{0}$ has $2n$ zeros on $\T$, counting multiplicities.
The set $F$ is a finite union of disjoint closed intervals of positive
length, and all zeros of $T_{0}$ lie in the interior of $F$.
\end{lemma}

By \eqref{Equation 2.1}, Konyagin's argument for the zero count
\cite[Lemma~2]{MR} applies unchanged with $\alpha=A_{n}(a)$ in place of $1/2$.

The intervals of $F$ are the closures of the gaps in the decomposition
of $E_{0}$ in \cite{MR}. Since $c>0$, all zeros of $T_{0}$ lie
in these open gaps, and the argument of \cite[Corollary~1]{MR} gives
at least one zero in each.

We adapt the translation argument of Abreu and Speckbacher
\cite[Sections~6--8]{AS} to $L^1$.

\begin{lemma}\label{Lemma 2.3}
The set $F$ is an interval.
\end{lemma}

\begin{proof}
Suppose that $F$ has at least two components. Choose a component
$I$ containing a zero of $T_{0}$ and put $J=F\setminus I$. By
Lemma~\ref{Lemma 2.2}, both $I$ and $J$ have positive measure and all
$2n$ zeros of $T_{0}$, counted with multiplicities, belong to $I\cup J$.

Let $x_{1},\ldots,x_{2n}$ be the zeros of $T_{0}$,
counted with multiplicities. Putting $z=e^{ix}$, we have
$$T_{0}(x)=\sum_{k=-n}^{n}c_{k}z^{k}=z^{-n}A(z),\qquad
A(z)=\sum_{k=-n}^{n}c_{k}z^{n+k}.$$
Since $e^{ix}-e^{ix_{j}}$ has a simple zero at $x_{j}$,
the zeros $e^{ix_{1}},\ldots,e^{ix_{2n}}$ of $A$ have the same
multiplicities as the corresponding zeros of $T_{0}$. Thus,
$\deg A\leq2n$ gives
$$A(z)=C_{0}\prod_{j=1}^{2n}(z-e^{ix_{j}})$$
for some $C_{0}\in\mathbb{C}\setminus\{0\}$. Using the identity
$$e^{ix}-e^{ix_{j}}
=2ie^{i(x+x_{j})/2}\sin\frac{x-x_{j}}{2},$$
we obtain
$$T_{0}(x)=C\prod_{j=1}^{2n}\sin\frac{x-x_{j}}{2},$$
where $C\in\mathbb{R}\setminus\{0\}$, since $T_{0}$ is real-valued. Write $T_{0}=PQ$, where
$$P(x)=C\prod_{x_{j}\in I}\sin\frac{x-x_{j}}{2},\qquad
Q(x)=\prod_{x_{j}\in J}\sin\frac{x-x_{j}}{2}.$$
If $J$ contains no zeros, we take $Q=1$.

We translate $I$ together with its zeros and keep $J$ fixed. Put
$$F_{t}=(I+t)\cup J,\qquad T_{t}(x)=P(x-t)Q(x).$$
Each zero $x_{j}$ in $I$ moves to $x_{j}+t$, while those in $J$ remain
fixed. Since $I$ and $J$ are disjoint compact sets,
$d=\operatorname{dist}(I,J)>0$. For $|t|<d$ we have
$(I+t)\cap J=\varnothing$ and hence
$$|F_{t}|=|I+t|+|J|=|I|+|J|=2\pi-2a.$$
By the product-to-sum identities, the product of two sine or cosine
factors with arguments $(x-u)/2$ and $(x-v)/2$ belongs to
$\mathcal T_{1}$. Pairing the $2n$ factors of $T_{t}$ gives $T_{t}\in\Tn$.

Since $|\T\setminus F_{t}|=2a$, the definition of $\alpha=A_{n}(a)$ gives
\begin{align*}
h(t)&:=\int_{F_{t}}|T_{t}(x)|\,dx-(1-\alpha)\|T_{t}\|_{1}\\
&=\alpha\|T_{t}\|_{1}-\int_{\T\setminus F_{t}}|T_{t}(x)|\,dx\geq0.
\end{align*}
By extremality, $h(0)=\alpha\|T_{0}\|_{1}-\int_{E_{0}}|T_{0}(x)|\,dx=0$.
Thus $h$ has a local minimum at zero. Substituting $y=x-t$ on $I+t$ gives
$$\int_{I+t}|P(x-t)|\,|Q(x)|\,dx
=\int_{I} |P(y)|\,|Q(y+t)|\,dy.$$
We can now write $h$ as a sum of integrals over fixed sets,
\begin{equation}\label{Equation 2.3}
\begin{aligned}
h(t)&=\int_{I} |P(x)|\,|Q(x+t)|\,dx
+\int_{J} |P(x-t)|\,|Q(x)|\,dx\\
&\qquad -(1-\alpha)\int_{\T} |P(x-t)|\,|Q(x)|\,dx.
\end{aligned}
\end{equation}

All the zeros of $Q$ lie in $J$ and all the zeros of $P$ lie in
$I$. Hence, for $|t|<d$,
$$Q(x+t)\ne0\quad (x\in I),\qquad
P(x-t)\ne0\quad (x\in J).$$
In particular, the factors depending on $t$ in the first two
integrals in \eqref{Equation 2.3} are smooth in $t$, and their
first two derivatives are uniformly bounded for $|t|\leq d/2$.
Differentiating under the integral sign, we get
\begin{align*}
\left.\frac{d^{2}}{dt^{2}}\right|_{t=0}
\int_{I} |P(x)|\,|Q(x+t)|\,dx
&=\int_{I} |P(x)|(|Q|)''(x)\,dx,\\
\left.\frac{d^{2}}{dt^{2}}\right|_{t=0}
\int_{J} |P(x-t)|\,|Q(x)|\,dx
&=\int_{J} (|P|)''(x)|Q(x)|\,dx.
\end{align*}

In the last integral, $|P|$ and $|Q|$ need not be differentiable
at their zeros. To differentiate each factor only once, we use
the $2\pi$-periodicity of $|P|$ and $|Q|$ and write
$$G(t):=\int_{\T} |P(x-t)|\,|Q(x)|\,dx
=\int_{\T} |P(x)|\,|Q(x+t)|\,dx.$$
For fixed $t$, the difference quotient of $|Q(x+t)|$ converges to
$(|Q|)'(x+t)$ except possibly at the finitely many zeros of $Q(x+t)$.
By the reverse triangle inequality and the mean value theorem,
$$\left|\frac{|Q(x+t+s)|-|Q(x+t)|}{s}\right|
\le \frac{|Q(x+t+s)-Q(x+t)|}{|s|}
\le \|Q'\|_{\infty}.$$
Thus $|P(x)|\|Q'\|_{\infty}$ bounds the absolute values of the
difference quotients of the integrand. By dominated convergence,
followed by a change of variables,
$$G'(t)=\int_{\T} |P(x)|(|Q|)'(x+t)\,dx
=\int_{\T} |P(x-t)|(|Q|)'(x)\,dx.$$
The change of variables in the last equality allows us to keep
$(|Q|)'(x)$ fixed when we differentiate once more. At $t=0$,
the difference quotients of the integrand converge almost everywhere
to $-(|P|)'(|Q|)'$ and are bounded in absolute value by
$\|P'\|_{\infty}\|Q'\|_{\infty}$. A second application of dominated
convergence gives
$$G''(0)=\lim_{s\to0}\int_{\T}
\frac{|P(x-s)|-|P(x)|}{s} (|Q|)'(x)\,dx
=-\int_{\T} (|P|)'(x)(|Q|)'(x)\,dx.$$
Since $h$ has a local minimum at zero, \eqref{Equation 2.3} yields
\begin{equation}\label{Equation 2.4}
\begin{aligned}
0\leq h''(0)
&=\int_{I}|P(x)|(|Q|)''(x)\,dx+\int_{J}(|P|)''(x)|Q(x)|\,dx\\
&\quad +(1-\alpha)\int_{\T}(|P|)'(x)(|Q|)'(x)\,dx.
\end{aligned}
\end{equation}

To eliminate the last integral in \eqref{Equation 2.4}, we take $H=P'Q'$
in \eqref{Equation 2.1}. To see that $P'Q'\in\Tn$, observe that
differentiating a sine factor replaces it by one half of the
corresponding cosine. Thus each term in the product $P'Q'$ still
contains $2n$ factors, which we pair as above. If $Q=1$, then $P'Q'=0$.
Since $T_{0}=PQ$, almost everywhere we have
$$(|P|)'(|Q|)'=P'Q'\sgn P\sgn Q=P'Q'\sgn T_{0}.$$
Consequently, by \eqref{Equation 2.1},
$$\int_{E_{0}}(|P|)'(x)(|Q|)'(x)\,dx
=\alpha\int_{\T}(|P|)'(x)(|Q|)'(x)\,dx.$$
Since $F=\T\setminus E_{0}$, it follows that
\begin{align*}
\int_{F}(|P|)'(x)(|Q|)'(x)\,dx
&=\int_{\T}(|P|)'(x)(|Q|)'(x)\,dx
-\int_{E_{0}}(|P|)'(x)(|Q|)'(x)\,dx\\
&=(1-\alpha)\int_{\T}(|P|)'(x)(|Q|)'(x)\,dx.
\end{align*}
Substituting this into \eqref{Equation 2.4} and recalling that
$F=I\cup J$, we obtain
\begin{equation}\label{Equation 2.5}
\begin{aligned}
h''(0)
&=\int_{I}\bigl(|P(x)|(|Q|)''(x)+(|P|)'(x)(|Q|)'(x)\bigr)\,dx\\
&\quad+\int_{J}\bigl((|P|)''(x)|Q(x)|+(|P|)'(x)(|Q|)'(x)\bigr)\,dx\\
&=\int_{I}\bigl(|P|(|Q|)'\bigr)'(x)\,dx
+\int_{J}\bigl((|P|)'|Q|\bigr)'(x)\,dx.
\end{aligned}
\end{equation}

If $u$ is an endpoint of a component of $F$, then $|T_{0}(u)|=c$.
Indeed, $|T_{0}(u)|\leq c$, and strict inequality would imply that
$u$ is an interior point of $F$. Write $I=[u,v]$. Since $T_{0}=PQ$ and $Q$ has no zeros
on $I$, we have
$$|P(u)|=\frac{c}{|Q(u)|},\qquad
|P(v)|=\frac{c}{|Q(v)|}.$$
The function $|P|(|Q|)'$ is absolutely continuous on $I$, since
$|P|$ is Lipschitz and $|Q|$ is smooth near $I$. By the fundamental theorem of calculus,
\begin{align*}
\int_{I}\bigl(|P|(|Q|)'\bigr)'(x)\,dx
&=|P(v)|(|Q|)'(v)-|P(u)|(|Q|)'(u)\\
&=c\left(\frac{(|Q|)'(v)}{|Q(v)|}
-\frac{(|Q|)'(u)}{|Q(u)|}\right)\\
&=c\bigl((\log|Q|)'(v)-(\log|Q|)'(u)\bigr)\\
&=c\int_{I}(\log|Q|)''(x)\,dx.
\end{align*}

Similarly, since $P$ has no zeros on $J$, for each component
$[s,r]$ of $J$ we obtain

\begin{align*}
\int_{s}^{r}\bigl((|P|)'|Q|\bigr)'(x)\,dx
&=c\left(\frac{(|P|)'(r)}{|P(r)|}
-\frac{(|P|)'(s)}{|P(s)|}\right)\\
&=c\int_{s}^{r}(\log|P|)''(x)\,dx.
\end{align*}
Summing over all the components of $J$ and using
\eqref{Equation 2.5}, we get
\begin{equation}\label{Equation 2.6}
0\leq h''(0)=c\int_{I}(\log|Q|)''(x)\,dx
+c\int_{J}(\log|P|)''(x)\,dx.
\end{equation}

Finally, for $x\ne x_{j}$ on $\T$ we have
$$\frac{d^2}{dx^2}\log\left|\sin\frac{x-x_{j}}{2}\right|
=\frac{d}{dx}\left(\frac12\cot\frac{x-x_{j}}{2}\right)
=-\frac{1}{4\sin^2((x-x_{j})/2)}.$$
For $x\in J$, taking logarithms in the formula for $|P|$ gives
$$\log|P(x)|=\log|C|+\sum_{x_{j}\in I}
\log\left|\sin\frac{x-x_{j}}{2}\right|.$$
Using the analogous expression for $\log|Q|$ on $I$ and
differentiating twice, as in \cite[Eq.~(14)]{AS}, we obtain
\begin{align*}
(\log|Q(x)|)''&=-\frac14\sum_{x_{j}\in J}
\frac{1}{\sin^2((x-x_{j})/2)}\le0
&&(x\in I),\\
(\log|P(x)|)''&=-\frac14\sum_{x_{j}\in I}
\frac{1}{\sin^2((x-x_{j})/2)}<0
&&(x\in J).
\end{align*}
The first sum vanishes if $Q=1$. The second sum is nonempty by
the choice of $I$. Since $c>0$ and $|J|>0$, it follows that
$h''(0)<0$, contradicting \eqref{Equation 2.6}. Thus $F$ is an interval.
\end{proof}

\begin{proof}[Proof of Theorem~\ref{Theorem 1.1}]
Let $(T_{0},E_{0})$ be an arbitrary extremal pair for $A_{n}(a)$
and put $\alpha=A_{n}(a)$. By Lemma~\ref{Lemma 2.3}, the complement
of $E_{0}$ is an interval in $\T$. Since $|E_{0}|=2a$, there exists
$x_{0}\in\T$ such that
$$E_{0}=x_{0}+[-a,a]$$
up to a null set. By Lemma~\ref{Lemma 2.1}, $|T_{0}(x)|>c$ almost
everywhere on this interval for some $c>0$. By continuity,
$$|T_{0}(x+x_{0})|\geq c>0,\qquad x\in[-a,a].$$
Thus $T_{0}$ has constant sign on $x_{0}+[-a,a]$. Put
$$\eps=\sgn T_{0}(x_{0}),\qquad V(x)=\eps T_{0}(x+x_{0}).$$
Then $V\in\Tn$, $\|V\|_{1}=1$, $V>0$ on $[-a,a]$ and
$$\int_{-a}^{a}V(x)\,dx
=\int_{E_{0}}|T_{0}(x)|\,dx=A_{n}(a).$$
On the other hand, for every $U\in\Tn$ with $\|U\|_{1}=1$,
$$\int_{-a}^{a}U(x)\,dx
\leq\int_{-a}^{a}|U(x)|\,dx\leq A_{n}(a).$$
This proves \eqref{Equation 1.1}, with $V$ as a maximizer.

We next show that all the zeros of $V$ are simple. Since $V>0$
on $[-a,a]$, applying \eqref{Equation 2.1} to $(V,[-a,a])$ gives
\begin{equation}\label{Equation 2.7}
\int_{-a}^{a}H(x)\,dx
=\alpha\int_{\T}H(x)\sgn V(x)\,dx,
\qquad H\in\Tn.
\end{equation}
Put $g(x)=\1_{[-a,a]}(x)-\alpha\sgn V(x)$. Then
$$\int_{\T}H(x)g(x)\,dx=0,\qquad H\in\Tn.$$
Since $0<\alpha<1$ and $V>0$ on $[-a,a]$, we have
$$g(x)=
\begin{cases}
1-\alpha,& x\in[-a,a],\\
-\alpha\sgn V(x),& x\in\T\setminus[-a,a].
\end{cases}$$
By continuity, $V$ is positive in a neighborhood of each endpoint.
Thus $g$ changes sign at $\pm a$ and, elsewhere, precisely at the
sign-changing zeros of $V$.

Since $V$ has finitely many zeros, $g$ has finitely many sign
changes. Their number is even, since after one period the sign of
$g$ returns to its initial value. Denote the points of sign change
by $y_{1},\ldots,y_{2k}$.
If $k\leq n$, then pairing the factors gives
$$H(x)=\prod_{j=1}^{2k}\sin\frac{x-y_{j}}{2}
\in\mathcal T_{k}\subseteq\Tn.$$
The zeros of $H$ on $\T$ are precisely $y_{1},\ldots,y_{2k}$,
and each is simple. Hence $H$ and $g$ change sign at the same
points, so $Hg$ has constant sign and is nonzero almost everywhere.
This contradicts $\int_{\T}H(x)g(x)\,dx=0$. Thus $k\geq n+1$.

Excluding the two sign changes at $\pm a$, we get $2k-2\geq2n$
distinct sign-changing zeros of $V$ outside $[-a,a]$.
By Lemma~\ref{Lemma 2.2}, $V$ has exactly $2n$ zeros counted
with multiplicities. Hence all its zeros are simple.

Let $U$ be any maximizer in \eqref{Equation 1.1}. Taking $H=U$ in
\eqref{Equation 2.7}, we obtain
$$\alpha=\int_{-a}^{a}U(x)\,dx
=\alpha\int_{\T}U(x)\sgn V(x)\,dx.$$
Since $\alpha>0$ and $\|U\|_{1}=1$, it follows that
$$\int_{\T}\bigl(|U(x)|-U(x)\sgn V(x)\bigr)\,dx=0.$$
Since $U(x)\sgn V(x)\leq |U(x)|$, the integrand is nonnegative.
Hence $U(x)V(x)\geq0$ almost
everywhere and, by continuity, everywhere on $\T$.
Since $V$ changes sign at each of its zeros, $U$ vanishes at
each of them. For $z=e^{ix}$ the algebraic polynomials
$z^{n}U(x)$ and $z^{n}V(x)$ have degree at most $2n$ and share
$2n$ distinct roots. Thus $U=\lambda V$ for some $\lambda\in\R$.
Integrating over $[-a,a]$ gives $\alpha=\lambda\alpha$, so $U=V$.

Denote the unique maximizer in \eqref{Equation 1.1} by $T_{a}$.
Since $T_{a}(-\cdot)$ has the same norm and the same integral
over $[-a,a]$, by uniqueness $T_{a}(-x)=T_{a}(x)$.
Recalling that $V(x)=\eps T_{0}(x+x_{0})=T_{a}(x)$, we obtain
$$E_{0}=x_{0}+[-a,a],\qquad T_{0}(x)=\eps T_{a}(x-x_{0}).$$
Conversely, for any $x_{0}\in\T$ and $\eps\in\{-1,1\}$, this
pair is admissible and
$$\int_{E_{0}}|T_{0}(x)|\,dx
=\int_{-a}^{a}|T_{a}(x)|\,dx
=\int_{-a}^{a}T_{a}(x)\,dx=A_{n}(a).$$
This completes the proof.
\end{proof}

\section{The sharp constants}\label{Section 3}

By \eqref{Equation 1.2}, in order to determine $m_{n}(\alpha)$ it
suffices to find $a$ such that $A_{n}(a)=\alpha$. We shall
determine $a$ and the positive zeros of $T_{a}$ simultaneously.

\begin{theorem}\label{Theorem 3.1}
Let $n\geq1$ and $0<\alpha<1$. The system in the unknowns
$a,\theta_{1},\ldots,\theta_{n}$
\begin{equation}\label{Equation 3.1}
\begin{aligned}
a&=\alpha\left((-1)^{n}\pi+
2\sum_{j=1}^{n}(-1)^{j-1}\theta_{j}\right),\\
\sin(ka)&=2\alpha\sum_{j=1}^{n}(-1)^{j-1}\sin(k\theta_{j}),
\qquad 1\leq k\leq n,
\end{aligned}
\end{equation}
has a unique solution in the region $0<a<\theta_{1}<\cdots<\theta_{n}<\pi$.
Denote this solution by $(a_{*},x_{1},\ldots,x_{n})$. Then
$$a_{*}=A_{n}^{-1}(\alpha),\qquad m_{n}(\alpha)=2a_{*}.$$
Up to a common translation and multiplication of the polynomial by
a nonzero constant, the unique extremal pair for $m_{n}(\alpha)$ is
$$E_{0}=[-a_{*},a_{*}],\qquad T_{0}=\frac{Q_{*}}{\|Q_{*}\|_{1}},\qquad
Q_{*}(x)=\prod_{j=1}^{n}(\cos x-\cos x_{j}).$$
\end{theorem}

\begin{proof}
\emph{Existence.}
By Lemma~\ref{Lemma 2.1}, there exists a unique $a_{*}\in(0,\pi)$
such that $A_{n}(a_{*})=\alpha$. By Theorem~\ref{Theorem 1.1},
$T_{a_{*}}$ is even, positive on $[-a_{*},a_{*}]$ and has $2n$
simple zeros. Since $T_{a_{*}}'$ is odd and $2\pi$-periodic,
$T_{a_{*}}'(\pi)=0$. Thus $\pi$ cannot be a simple zero, and
the zeros of $T_{a_{*}}$ are
$$\pm x_{1},\ldots,\pm x_{n},\qquad
a_{*}<x_{1}<\cdots<x_{n}<\pi.$$
Pairing the factors corresponding to $x_{j}$ and $-x_{j}$ in the
sine product obtained in the proof of Lemma~\ref{Lemma 2.3}, we get
$$T_{a_{*}}(x)=C_{0}\prod_{j=1}^{n}
\sin\frac{x-x_{j}}{2}\sin\frac{x+x_{j}}{2}
=\frac{(-1)^{n}C_{0}}{2^{n}}Q_{*}(x).$$
Since $T_{a_{*}}(0)>0$ and $Q_{*}(0)>0$, the constant multiplying
$Q_{*}$ is positive. Hence $T_{a_{*}}=Q_{*}/\|Q_{*}\|_{1}$.

Put $x_{0}=0$ and $x_{n+1}=\pi$. Since $T_{a_{*}}$ changes sign
at each of its zeros, $\sgn T_{a_{*}}(x)=(-1)^{j}$ for
$x\in(x_{j},x_{j+1})$. Thus, by \eqref{Equation 2.7}, for every even
$H\in\Tn$ we have
$$\int_{0}^{a_{*}}H(x)\,dx
=\alpha\int_{0}^{\pi}H(x)\sgn T_{a_{*}}(x)\,dx
=\alpha\sum_{j=0}^{n}(-1)^{j}\int_{x_{j}}^{x_{j+1}}H(x)\,dx.$$
Taking $H(x)=1$ and $H(x)=\cos(kx)$, $1\leq k\leq n$, we get
\begin{align*}
a_{*}
&=\alpha\sum_{j=0}^{n}(-1)^{j}(x_{j+1}-x_{j})
=\alpha\left((-1)^{n}\pi+2\sum_{j=1}^{n}(-1)^{j-1}x_{j}\right),\\
\sin(ka_{*})
&=\alpha\sum_{j=0}^{n}(-1)^{j}
\bigl(\sin(kx_{j+1})-\sin(kx_{j})\bigr)\\
&=2\alpha\sum_{j=1}^{n}(-1)^{j-1}\sin(kx_{j}).
\end{align*}
Thus $(a_{*},x_{1},\ldots,x_{n})$ satisfies \eqref{Equation 3.1}.

\emph{Uniqueness.}
Let $(a,\theta_{1},\ldots,\theta_{n})$ be any solution of
\eqref{Equation 3.1} with $0<a<\theta_{1}<\cdots<\theta_{n}<\pi$. Put
$$Q(x)=\prod_{j=1}^{n}(\cos x-\cos\theta_{j}),\qquad
\theta_{0}=0,\quad\theta_{n+1}=\pi.$$
Notice that $Q\in\Tn$ is even and positive on $[-a,a]$.
Since $\cos x$ is strictly decreasing on $[0,\pi]$, for
$x\in(\theta_{j},\theta_{j+1})$ precisely the first $j$ factors
are negative. Thus $\sgn Q(x)=(-1)^{j}$ on this interval.

By the preceding computation and \eqref{Equation 3.1}, we have
\begin{align*}
\alpha\int_{0}^{\pi}\sgn Q(x)\,dx
&=\alpha\left((-1)^{n}\pi+
2\sum_{j=1}^{n}(-1)^{j-1}\theta_{j}\right)=a,\\
\alpha\int_{0}^{\pi}\cos(kx)\sgn Q(x)\,dx
&=\frac{2\alpha}{k}\sum_{j=1}^{n}(-1)^{j-1}\sin(k\theta_{j})
=\int_{0}^{a}\cos(kx)\,dx.
\end{align*}
Since $Q$ is even, both $\sin(kx)$ and $\sin(kx)\sgn Q(x)$
are odd. Hence, by symmetry and linearity,
\begin{equation}\label{Equation 3.2}
\int_{-a}^{a}H(x)\,dx
=\alpha\int_{\T}H(x)\sgn Q(x)\,dx,\qquad H\in\Tn.
\end{equation}
Consequently, $\int_{-a}^{a}H(x)\,dx\leq\alpha\|H\|_{1}$, and
by Theorem~\ref{Theorem 1.1}, $A_{n}(a)\leq\alpha$. On the other hand,
taking $H=Q$ in \eqref{Equation 3.2}, we get
$$A_{n}(a)\geq\frac{1}{\|Q\|_{1}}\int_{-a}^{a}Q(x)\,dx
=\frac{\alpha}{\|Q\|_{1}}\int_{\T}|Q(x)|\,dx=\alpha.$$
Thus $A_{n}(a)=\alpha=A_{n}(a_{*})$, and strict monotonicity gives
$a=a_{*}$. Moreover, $Q/\|Q\|_{1}$ attains the maximum in
\eqref{Equation 1.1}. By uniqueness,
$$\frac{Q}{\|Q\|_{1}}=T_{a_{*}}=\frac{Q_{*}}{\|Q_{*}\|_{1}}.$$
The positive zeros of $Q$ and $Q_{*}$ therefore coincide. Since
they are listed in increasing order, $\theta_{j}=x_{j}$ for
$1\leq j\leq n$.

Finally, by \eqref{Equation 1.2}, $m_{n}(\alpha)=2a_{*}$. If $(T,E)$
is extremal for $m_{n}(\alpha)$, then
$$\alpha\leq\frac{\int_{E}|T(x)|\,dx}{\|T\|_{1}}
\leq A_{n}(a_{*})=\alpha.$$
Thus $(T/\|T\|_{1},E)$ is extremal for $A_{n}(a_{*})$. By
Theorem~\ref{Theorem 1.1}, $E=t+[-a_{*},a_{*}]$ and
$T(x)=\lambda Q_{*}(x-t)$ for some $t\in\T$ and $\lambda\ne0$.
Conversely, every such pair satisfies $|E|=2a_{*}$ and
\begin{equation*}
\frac{\int_{E}|T(x)|\,dx}{\|T\|_{1}}
=\int_{-a_{*}}^{a_{*}}T_{a_{*}}(x)\,dx=A_{n}(a_{*})=\alpha.
\qedhere
\end{equation*}
\end{proof}

\medskip
\noindent\emph{The case $\alpha=1/2$.}
By Corollary~\ref{Corollary 1.2}, $a_{*}=\pi/(2(n+1))$ and
$T_{a_{*}}=R_{n}/\|R_{n}\|_{1}$. The zeros of $\cos((n+1)x)$
in $(0,\pi)$ are $(2j+1)a_{*}$, $0\leq j\leq n$. At $a_{*}$ the
numerator and denominator of $R_{n}$ both have a simple zero, so
their quotient has a nonzero limit. The remaining $n$ zeros give
the unique solution of \eqref{Equation 3.1},
$$a_{*}=\frac{\pi}{2(n+1)},\qquad
x_{j}=\frac{(2j+1)\pi}{2(n+1)},\quad 1\leq j\leq n.$$

\begin{remark}\label{Remark 3.2}
Given $f\in L^{1}(\T)$, we say that $T_{0}\in\Tn$ is a best
$L^{1}$-approximant to $f$ from $\Tn$ if
$\|f-T_{0}\|_{1}=\inf_{T\in\Tn}\|f-T\|_{1}$.
Following Benyamini, Kro\'o and Pinkus \cite{BKP}, let
$\alpha^{*}(\Tn)$ be the supremum of all $s\in[0,2\pi]$ such that
zero is a best $L^{1}$-approximant to every $f\in L^{1}(\T)$
supported on a measurable set of measure at most $s$.

By \cite[Corollary~5]{BKP}, this property is equivalent to
$\int_{E}|T(x)|\,dx\leq\|T\|_{1}/2$ for all $T\in\Tn$ and
$|E|\leq s$. By the definition and monotonicity of $A_{n}$, this is
equivalent to $A_{n}(s/2)\leq1/2$. Thus, by \eqref{Equation 1.2} and
Corollary~\ref{Corollary 1.2},
$$\alpha^{*}(\Tn)=2A_{n}^{-1}(1/2)=m_{n}(1/2)=\frac{\pi}{n+1}.$$
Moreover, if $f$ is supported on $E$ with $|E|<\pi/(n+1)$, then
for every nonzero $T\in\Tn$, by Corollary~\ref{Corollary 1.2},
\begin{align*}
\|f-T\|_{1}
&=\int_{E}|f(x)-T(x)|\,dx+\int_{\T\setminus E}|T(x)|\,dx\\
&\geq\|f\|_{1}+\|T\|_{1}-2\int_{E}|T(x)|\,dx>\|f\|_{1}.
\end{align*}
Thus zero is the unique best $L^{1}$-approximant to $f$ from $\Tn$.
\end{remark}

\section*{Acknowledgments}

The author acknowledges the use of AI tools. All mathematical
arguments and proofs in the final manuscript were checked and
written by the author.

\end{document}